\documentclass[12 point, a4paper, reqno]{amsart}
\usepackage[english]{babel}
\usepackage{amsthm, fullpage}
\usepackage{graphicx}  
\usepackage{amsfonts}
\usepackage{amsopn}
\usepackage{amsmath, amsfonts, amssymb, amscd, amsthm}
\usepackage{enumitem}
\usepackage{yhmath}
\usepackage{setspace}
\usepackage{mathtools}
\usepackage[all]{xy}

\newtheorem{theorem}{Theorem}[section]
\newtheorem{lemma}[theorem]{Lemma}
\newtheorem{proposition}[theorem]{Proposition}

\theoremstyle{definition}

\theoremstyle{remark}
\newtheorem{remark}[theorem]{Remark}
\theoremstyle{example}

\theoremstyle{note}

\numberwithin{equation}{section}

\DeclareMathOperator{\Hom}{Hom}

\DeclareMathOperator{\SL}{SL}
\DeclareMathOperator{\Ker}{Ker}

\DeclareMathOperator{\M}{M}
\DeclareMathOperator{\Sp}{Sp}

\usepackage[colorlinks]{hyperref}

\usepackage{comment}

\usepackage{mathabx} 

\newcommand{\C}{\mathbb{C}} 

\begin{document}
\title{Self-dual representations of $\widetilde{\SL}(2)$}

\author{Ila Ahmad} 
\address{Ila Ahmad\\
Department of Mathematics\\
IISER Bhopal\\
Bhopal, Madhya Pradesh 462066, India}
\email{ila23@iiserb.ac.in}

\author{Kumar Balasubramanian}
\address{Kumar Balasubramanian\\
Department of Mathematics\\
IISER Bhopal\\
Bhopal, Madhya Pradesh 462066, India}
\email{bkumar@iiserb.ac.in}

\author{Sanjeev Kumar Pandey} 
\address{Sanjeev Kumar Pandey\\
Department of Mathematics\\
IISER Bhopal\\
Bhopal, Madhya Pradesh 462066, India}
\email{sanjeevpandey@iiserb.ac.in}

\author{Varsha Vasudevan} 
\address{Varsha Vasudevan\\
Department of Mathematics\\
IISER Bhopal\\
Bhopal, Madhya Pradesh 462066, India}
\email{varsha23@iiserb.ac.in}

\maketitle

\begin{abstract} Let $F$ be a non-Archimedean local field of characteristic zero and  $G=\SL(2,F)$. Let $\widetilde{G}=\widetilde{\SL}(2,F)$ be the metaplectic double cover of $G$. Let $\pi$ be an irreducible smooth genuine self-dual generic representation of $\widetilde{G}$. In this paper, we adapt the compact approximation technique of Rodier and use it to prove an analogue of a result of Prasad for the sign of $\pi$.
\end{abstract}

\section{Introduction} Let $F$ be a non-Archimedean local field of characteristic $0$. Let $\mathfrak{o}$ be the ring of integers in $F$ and let $\mathfrak{p}$ be the unique principal maximal ideal in $\mathfrak{o}$. Let $k_{F}$ be the finite residue field of order $q$. 
Throughout, we assume that $q$ is odd and that $-1$ is a square in $F^{\times}.$
Let $\widetilde{G}=\widetilde{\SL}(2,F)$ be the metaplectic double cover of $G=\SL(2,F)$. Let $(\pi,V)$ be an irreducible smooth genuine complex representation of $\widetilde{G}$. It is known that such representations are admissible (see Lemma~2.1 in \cite{Hanzer-Ivan}). We let $(\pi^{\vee}, V^{\vee})$ denote the smooth dual or the contragredient of $(\pi,V)$. Suppose that $\pi\simeq \pi^{\vee}$, using Schur's Lemma, it follows that there exists a non-degenerate $\widetilde{G}$-invariant bilinear form on $V$ which is unique up to scalars. It is easy to see that this bilinear form is either symmetric or skew-symmetric (see \S~\ref{sign of a rep}). Accordingly, we set
\begin{equation*}
\varepsilon{(\pi)} =
\begin{cases}
\;\;\;1 & \text{if the form is symmetric}\\
-1 & \text{if the form is skew-symmetric}
\end{cases}
\end{equation*}
which we call the sign of $\pi$. We call the representation $\pi$ to be orthogonal or symplectic depending on whether $\varepsilon(\pi)=1$ or $-1$. The sign of an irreducible self-dual representation is well understood for connected compact Lie groups and certain classes of finite groups of Lie type. When $G$ is a connected compact Lie group, it is known that the sign can be computed using the dominant weight attached to the representation \cite{brocker-tom}. For finite groups of Lie type, computing the sign (Frobenius-Schur indicator) involves tedious conjugacy class computations \cite{Gow[2]}. In \cite{Pra[1]}, Prasad gave a method to compute the sign for generic representations of finite groups of Lie type. He used his method to determine the sign for many classical groups of Lie type, avoiding difficult computations. In subsequent work \cite{Pra[2]}, Prasad extended his idea for reductive $p$-adic groups. There is also some recent work on understanding these signs for certain classes of representations of reductive $p$-adic groups (\cite{Kum[1]}, \cite{Kum[2]} and \cite{Kum[3]}). \\

In this paper, we prove an analogue of a result of Prasad (Proposition 2 in \cite{Pra[2]}) to determine the sign for a genuine self-dual representation of $\widetilde{G}$. The assumption that $q$ is odd is used in the compact approximation idea of Rodier and $-1$ is a square in $F^{\times}$ is needed in our case to extend the method of Prasad for computing the sign. To our knowledge, this is a first result discussing the sign in the context of covering groups. Before we state our result, we set up some notation. Let $U$ be the subgroup of upper triangular unipotent matrices in $G$ and let $\widetilde{U}=p^{-1}(U)$, where $p:\widetilde{G}\rightarrow G$ is the projection of $\widetilde{G}$ onto $G$. Let $\tilde{\psi}: \widetilde{U}\rightarrow \mathbb{C}^{\times}$ be a character of $\widetilde{U}$ (see \S~\ref{result-of-Szpruch}) and let $\omega_{\pi}$ denote the central character of $\pi$.\\

\begin{theorem}[Main Theorem] Let $(\pi, V)$ be an irreducible smooth genuine $\tilde{\psi}$-generic representation of $\widetilde{G}$. Suppose that $\pi$ is self-dual. There exists $\tilde{s}\in \widetilde{G}$ with $\tilde{s}^{2}= (-I_2, 1)$ such that 
\[\varepsilon(\pi)=\omega_{\pi}(\tilde{s}^{2}). \]
\end{theorem}

\vspace{0.25cm}

The technique of Prasad works only for generic representations of $G=G(F)$. In this case, a multiplicity one result of Shalika \cite{Shalika} is crucially used. In the context of covering groups such multiplicity one results may not always hold \cite{Gao-Shahidi-Szpruch}. However, there is a multiplicity one result for $\widetilde{\Sp}(2n,F)$ which is the double cover of the symplectic group \cite{Szpruch}. \\

The paper is organized as follows. In Section~\ref{preliminaries}, we recall some basic properties of the Hilbert symbol and a result of Prasad about the sign. We further state a result of Rodier on compact approximation of Whittaker models and a multiplicity one result of Szpruch that we need. In Section~\ref{Adapting Rodier's compact approximation to cover}, we extend some results of Rodier from \cite{Rod} to $\widetilde{G}$ and construct a compact approximation for $(\widetilde{U}, \tilde{\psi})$. We prove the main result in  Section~\ref{main-theorem}.

\section{preliminaries}\label{preliminaries}

In this section, we set up some notations and preliminaries that we need and recall a few results which will be used. Throughout, we let $F$ be a non-Archimedean local field of characteristic zero. We write $\mathfrak{o}$ for the ring of integers in $F$, $\mathfrak{p}$ for the unique maximal ideal in $\mathfrak{o}$ and $\varpi$ for the generator of $\mathfrak{p}$. We write $k_{F}$ for the finite residue field of order $q$.
We also assume that $q$ is odd and that $-1$ is a square in $F^{\times}.$
\subsection{Quadratic Hilbert symbol and its properties}

Let $F^{\times}$ be the group of non-zero elements in $F$ and let $\mu_{2}=\{\pm 1\}$. In this section, we recall some fundamental properties of the quadratic Hilbert symbol that we need. The quadratic Hilbert symbol is a map

\[\langle \, , \, \rangle: F^{\times}\times F^{\times}\rightarrow \mu_{2}\] defined by

\[\langle a,b\rangle = \begin{cases} +1, \text{ if } z^{2}-ax^{2}-by^{2}=0 \text{ has a non-trivial solution in } F^{3}\\
-1, \text{ otherwise }\end{cases}.\]

The following properties of the Hilbert symbol are well known. We record them in the proposition below.

\begin{proposition}\label{properties of the Hilbert symbol} The Hilbert symbol satisfies

\begin{enumerate}
\item[\emph{1)}] $\langle a,b\rangle = \langle b,a\rangle$ and $\langle a,c^{2}\rangle=1$.
\item[\emph{2)}] $\langle a,-a\rangle=1$ and $\langle a,1-a\rangle=1$ if $a\neq 1$.
\item[\emph{3)}] $\langle aa',b\rangle= \langle a,b \rangle \langle a',b \rangle$.
\item[\emph{4)}] $\langle a,b\rangle = \langle a,-ab\rangle = \langle a,(1-a)b\rangle$.
\item[\emph{5)}] If $\langle a,b\rangle = 1$ for all $a\in F^{\times}$, then $b\in (F^{\times})^{2}$.
\item[\emph{6)}] $\langle \alpha, \beta \rangle \langle - \alpha^{-1} \beta, \alpha + \beta \rangle=1$. 
\end{enumerate}
\end{proposition}

For 1)-5), we refer to Chapter 3, Section 1 in \cite{Ser} or Pg. 38 in \cite{KazPat[2]}. For 6), take  $a = - \beta \alpha^{-1}$ and $b = \alpha$ in 4) above.

\subsection{The metaplectic double cover of $\SL(2,F)$}   Throughout, we write $G=\SL(2,F)$ and $\widetilde{G}=\widetilde{\SL}(2,F)$ for the  metaplectic double cover of $G$. In this section, we recall the definition of $\widetilde{G}$ and a few basic facts about its topology. \\

We let $\mu_{2}=\{\pm 1\}$ and $\langle \, , \, \rangle$ to be the quadratic Hilbert symbol. 
The first explicit construction of a metaplectic double cover of $G$ was given by Kubota in \cite{Kub} by concretely describing a $2$-cocyle with values in $\mu_{2}$. For $g_{1}, g_{2}, r\in G$, the following simpler version of the Kubota cocycle $c: G\times G \rightarrow \mu_2$

$$
c(g_1, g_2)= \left<\frac{X(g_1g_2)}{X(g_1)},  \frac{X(g_1g_2)}{X(g_2)}\right>,
$$
where
$$
X(r)= \begin{cases} r_{21}& \text{if}\; r_{21}\neq 0\\r_{22} &\text{otherwise}
\end{cases}
$$
was given by Kazhdan and Patterson in \cite{KazPat[2]}. We take $\widetilde{G}$ to be the central extension of $G$ by $\mu_{2}$ determined by the $2$-cocycle $c$. Since $G$, $\mu_{2}$ are locally compact groups, Mackey's theorem (see Theorem 2 in \cite{Mac}) implies that $\widetilde{G}$ is a locally compact topological group and defines a topological central extension of $G$ by $\mu_{2}$. The group $\widetilde{G}$ constructed above is called the metaplectic double cover of $G$. It can be shown that the center $\widetilde{Z}$ of $\widetilde{G}$ is $\widetilde{Z}= \{(\pm I_2, \epsilon): \epsilon\in \mu_{2}\}.$ \\

It can be shown that the topology on $\widetilde{G}$ has a neighborhood base at the identity consisting of compact open subgroups. Before we give the construction of this basis, we recall a few preliminaries. \\

Let $p:\widetilde{G}\rightarrow G$ be the projection of $\widetilde{G}$ onto $G$. A map $\ell: G\rightarrow \widetilde{G}$ is called a \textit{section} if $p\circ \ell = 1_{G}$. Given a subgroup $H$ of $G$, we say that $\widetilde{G}$ \textit{splits} over $H$ if there exists a homomorphism $h: H\rightarrow \widetilde{G}$ such that $p\circ h =1_{H}$.
Let $\ell: G\rightarrow \widetilde{G}$ be the map $\ell(g)=(g,1)$. Then $\ell$ is a section and is called the natural or preferred section. \\

The topology of $\widetilde{G}$ is given by a neighborhood base at the identity element in $\widetilde{G}$ (see the paragraph below Theorem 2.2 in \cite{Gel}).  Let $G_{0}=\SL(2, \mathfrak{o})$ be the maximal compact open subgroup in $G$, and for $m\geq 1$, let $G_{m}= (1+\varpi^{m}\M(2,\mathfrak{o}))\cap G$. It is known that $\{G_{m}\}_{m\geq 0}$ is a neighborhood base at the identity in $G$ consisting of compact open subgroups. 
A neighborhood base at the identity for 
$\widetilde{G}$ is given by the sets of the form $(V,1)$ where $V\in \{G_{m}\}_{m\geq 0} $ and $c(V,V)$ is identically $1$.
  By part 1) of Lemma \ref{G-tilde-splits-over-G_m-and-H_m}, $\{(G_{m}, 1), m\geq 1 \}$ is a neighborhood base at the identity element in $\widetilde{G}$.

\subsection{Some preliminaries on signs}\label{sign of a rep} In this section, we briefly discuss the notion of sign for a self-dual representation. Let $G=G(F)$ be the group of $F$-points of a connected reductive algebraic group. Let $(\pi,V)$ be a smooth irreducible complex representation of $G$. We write $(\pi^{\vee}, V^{\vee})$ for the smooth dual or contragredient of $(\pi,V)$ and $\langle \, , \, \rangle$ for the canonical non-degenerate $G$-invariant pairing on $V \times V^{\vee}$ (given by evaluation). Suppose that $\pi\simeq \pi^{\vee}$. Let $t: (\pi,V)\rightarrow (\pi^{\vee}, V^{\vee})$ be an isomorphism. The map $t$ can be used to define a bilinear form on $V$ as follows:
\begin{displaymath}
(w_{1}, w_{2})= \langle w_{1}, t(w_{2})\rangle, \quad \forall w_{1}, w_{2}\in V.
\end{displaymath}
It is easy to see that $(\,,\,)$ is a non-degenerate form on $V$ that satisfies the following invariance property
\begin{equation}\label{G-inv}
(\pi(g)w_{1}, \pi(g)w_{2})= (w_{1}, w_{2}), \quad \forall w_{1}, w_{2}\in V \text{ and } g \in G.
\end{equation}
Let $(\, , \,)_{\ast}$ be a new bilinear form on $V$ defined by
\begin{equation*}
(w_{1} , w_{2})_{\ast} = (w_{2}, w_{1}).\\
\end{equation*}
Clearly, this form is again non-degenerate and $G$-invariant in the sense of \eqref{G-inv}. It follows from Schur's Lemma that
\begin{equation*}\label{dual}
(w_{1} , w_{2})_{\ast} = c(w_{1}, w_{2})
\end{equation*}
for some non-zero scalar $c$. A simple computation shows that $c\in \{\pm 1\}$. Indeed,
\begin{displaymath}
(w_{1},w_{2}) = (w_{2},w_{1})_{\ast} = c(w_{2},w_{1}) = c(w_{1},w_{2})_{\ast} = c^{2}(w_{1},w_{2}).
\end{displaymath}
We set $c=\varepsilon{(\pi)}$ and call it the (ordinary) sign of $\pi$. It clearly depends only on the equivalence class of $\pi$. To summarize, the form $(\,,\,)$ is symmetric or skew-symmetric and the sign $\varepsilon(\pi)$ determines its type. We call the representation $\pi$ to be orthogonal or symplectic depending on whether $\varepsilon(\pi)=1$ or $\varepsilon(\pi)=-1$. 

\begin{remark}
        In a similar way, we can define the sign $\varepsilon(\pi)$ for any irreducible smooth self-dual genuine complex representation $\pi$ of $\widetilde{G}=\widetilde{\SL}(2,F)$.
\end{remark}

\subsection{Rodier's theorem on compact approximation of Whittaker models} 

Let $G=G(F)$ be a split connected reductive algebraic group over $F$. Suppose also that the residual characteristic of $F$ is odd. Let $\psi_{0}$ be a non-trivial additive character of $F$ with $\Ker(\psi_0) = \mathfrak{o}$. Let $B=TU$ be a Borel subgroup in $G$ and $\psi$ be a non-degenerate character of $U$. In \cite[\S~III]{Rod}, Rodier constructs a sequence $(H_{m}, \psi_{m})$ of compact open subgroups $H_{m}$ and characters $\psi_{m}$ of $H_{m}$ which approximates the pair $(U,\psi)$ in a suitable sense and establishes the following:
\[\dim_{\mathbb{C}}\Hom_{U}(\pi,\psi)= \lim_{m\rightarrow \infty} \dim_{\mathbb{C}} \Hom_{H_{m}}(\pi, \psi_{m}) .\]
For the sake of clarity, we recall the statement of Rodier's theorem below. 

\begin{theorem}[Rodier] Let $\pi$ be an irreducible smooth representation of $G$ and $\psi$ be a non-degenerate character
of $U$. Then there exists a compact open subgroup $K$ of $G$ and a character $\psi_{K}$ of $K$ satisfying 
\[\psi_{K}|_{K\cap U}=\psi|_{K\cap U}\]
such that 
\[\dim_{\mathbb{C}} \Hom_{K}(\pi, \psi_{K}) = \dim_{\mathbb{C}}\Hom_{U}(\pi,\psi).\]
\end{theorem}

\subsubsection{Compact approximation for $(U, \psi)$}\label{Compact-approximation-for-SL(2,F)}

Let $G=\SL(2,F)$ and $U$ be the subgroup of upper triangular unipotent matrices in $G$. Let $\psi$ be the character of $U$ given by 
\begin{equation}\label{character-of-Unipotent-in-G}
    \psi\left(\begin{bmatrix} 1 & x \\ 0 & 1\end{bmatrix}\right) =\psi_{0}(x).
\end{equation} 
For $m \geq 1,$ let $$G_m = \left\{\begin{bmatrix}
    x & y  \\
    z & w
\end{bmatrix} \in G_0: x, w \in 1+ \mathfrak{p}^{m}, y, z \in \mathfrak{p}^{m} \right\}.$$ Let $U_m = U \cap G_m,$ $T_m = T \cap G_m$ and $U_m^{-} = U^{-} \cap G_m$, where $U^{-}$ and $T$ are the subgroups of lower triangular unipotent matrices and diagonal matrices in $G$. We have the following Iwahori factorization of $G_{m}$ given by $$G_m = U_m^{-} T_m U_m.$$  Let $\chi_m$ be the character of $G_m$ defined by $$\chi_m(g)= \chi_{m}(u^{-} t u) = \psi_{0}(\varpi^{-2m} u_{12}),$$ where $u = \begin{bmatrix}
    1 & u_{12}  \\
    0 & 1
\end{bmatrix} \in U_m$. Let $d = \begin{bmatrix}
    \varpi^{-1} & 0  \\
    0 & \varpi
\end{bmatrix}$ and let $H_m = d^{m} G_m d^{-m}$. Thus, we have $$H_m = \left\{ \begin{bmatrix}
    x & y  \\
    z & w
\end{bmatrix} : x, w \in 1+ \mathfrak{p}^{m}, y \in \mathfrak{p}^{-m}, z \in \mathfrak{p}^{3m} \right\}.$$
Let $\psi_m$ be the character of $H_m$ defined by $$\psi_m(h) = \chi_m(d^{-m} h d^{m}).$$ 
Then  $\{(H_m, \psi_m): m \geq 1 \}$ is a compact approximation for $(U, \psi)$. Using Rodier's theorem we have that for any  irreducible smooth representation $\pi$  of $G$, 
\[\lim_{m\rightarrow \infty}\dim_{\mathbb{C}} \Hom_{H_m}(\pi, \psi_{m}) = \dim_{\mathbb{C}}\Hom_{U}(\pi,\psi).\]

\subsection{A result of Prasad} 

Let $G=G(F)$ be the group of $F$-points of a quasi-split reductive group over $F$. Let $B=TU$ be a Borel subgroup in $G$. In this section, we recall a result of Prasad (see Proposition 2 in \cite{Pra[2]}).

\begin{proposition}[Prasad]\label{Prasad's lemma} Let $s$ be an element of $G$ which normalizes $U$ and whose square belongs to the center of $G$. Let $\psi: U\rightarrow \mathbb{C}^{\times}$ be a non-degenerate character of $U$ which is taken to its inverse by the inner conjugation action of $s$ on $U$. Suppose that $\pi$ is a generic irreducible representation of $G$. Then if $\pi$ is self-dual, it is orthogonal if and only if the element $s^{2}$ belonging to the center of $G$ operates by $1$ on $\pi$.
\end{proposition}

\begin{remark} Since $U$ is only locally compact, the restriction of $\pi$ to $U$ is not semi-simple. To overcome this difficulty, one uses Rodier's construction to get a compact approximation $(H_{m}, \psi_{m})$ of $(U,\psi)$ and then applies the trick of Prasad with $(H_{m}, \psi_{m})$. 
\end{remark}

Let $G=\SL(2,F)$ and  $(H_{m}, \psi_{m})$ be the compact approximation of $(U, \psi)$ obtained in \S~\ref{Compact-approximation-for-SL(2,F)}. We can show that there exists an element $s\in G$ such that it satisfies the conditions of Prasad's result for both the pairs $(H_{m}, \psi_{m})$ and $(U, \psi)$. To be precise, we have 

\begin{lemma}\label{Prasad's-lemma-SL(2)} Let $s=\begin{bmatrix} a & 0 \\ 0 & a^{-1}\end{bmatrix}\in T$, where $a\in F^{\times}$ is such that $a^{2}=-1$. Then we have
\begin{enumerate}
\item[\emph{1)}] $s^{2}\in Z(G)$. \\

\item[\emph{2)}] $\psi(sus^{-1})=\psi^{-1}(u), ~\forall u \in U$. \\

\item[\emph{3)}] $sH_{m}s^{-1}=H_{m}$.\\

\item[\emph{4)}] $\psi_{m}(shs^{-1})=\psi_{m}^{-1}(h), ~\forall h \in H_{m}.$

\end{enumerate}
\end{lemma}
The details of the above lemma are easy to verify.

\subsection{A result of Szpruch for $\widetilde{\SL}(2, F)$}\label{result-of-Szpruch} Let $G= \SL(2,F)$ and $U$ be the subgroup of upper triangular unipotent matrices in $G$. Let $\psi$ be the character of $U$ defined by \eqref{character-of-Unipotent-in-G}.
Let $\widetilde{U} = p^{-1}(U)$ where $p:\widetilde{G}\rightarrow G$ is the projection of $\widetilde{G}$ onto G. Since $c(U, U) =1,$ $\widetilde{G}$ splits over $U$ with respect to the natural section $\ell$. Thus, we have
$\widetilde{U} \cong U \times \mu_{2}$. Let $\tilde{\psi}$ be the character of $\widetilde{U}$ defined by 
\begin{equation}\label{psi tilde definition}
\tilde{\psi}((u ,\epsilon))=\epsilon \psi(u). 
\end{equation}
An irreducible smooth representation $\pi$ of 
$\widetilde{G}$ is said to be $\tilde{\psi}$-generic if 
$\Hom_{\widetilde{U}}(\pi, \tilde{\psi}) \neq 0$. We have the following result due to Szpruch (see Theorem 3.4 in \cite{Szpruch}).

\begin{theorem}[Szpruch]\label{Szpruch} Let  $\pi$ be an irreducible smooth admissible representation of $\widetilde{G}.$ Then $$\dim_{\mathbb{C}} \Hom_{\widetilde{U}}(\pi, \tilde{\psi}) \leq 1.$$
\end{theorem}

\begin{remark}\label{dimension is 1} If $\pi$ is $\tilde{\psi}$-generic, it follows that $$\dim_{\mathbb{C}} \Hom_{\widetilde{U}}(\pi, \tilde{\psi}) = 1.$$
\end{remark}

\section{Compact approximation for $(\widetilde{U}, \tilde{\psi})$}\label{Adapting Rodier's compact approximation to cover}
Rodier's theorem is proved for reductive $p$-adic groups. In this section, we construct a compact approximation for the pair $(\widetilde{U}, \tilde{\psi})$ and adapt his result to $\widetilde{\SL}(2,F)$. We continue with the notation of \S~\ref{Compact-approximation-for-SL(2,F)}. Let $G=\SL(2,F)$ and $\{(H_{m}, \psi_{m}): m\geq 1\}$ be the compact approximation of $(U, \psi)$. Let $\widetilde{U}=p^{-1}(U)$ and $\tilde{\psi}$ be the character of $\widetilde{U}$ defined in \eqref{psi tilde definition}. Before we proceed further, we record some preliminary results that we need. 
\begin{lemma}\label{elemnts-of-1+p-square} Suppose that characteristic of $k_{F}$ is odd and $x\in 1+\mathfrak{p}$. There exists $y\in \mathfrak{o}^{\times}$ such that $x=y^{2}$. In other words, every element in $1+\mathfrak{p}$ is a square in $\mathfrak{o}^{\times}$. 
\end{lemma}

\begin{proof} The result follows from a simple application of Hensel's lemma. 
\end{proof}

\begin{lemma}\label{G-tilde-splits-over-G_m-and-H_m}
For $m\geq 1$, we have \\

\begin{enumerate}
\item[\emph{1)}] $c|_{G_{m}\times G_{m}}=1.$ 
\vspace{0.2 cm}

\item[\emph{2)}] $c|_{H_{m}\times H_{m}}=1.$
\end{enumerate}
That is, $\widetilde{G}$ splits over $G_{m}$ and $H_m$ with respect to the natural section $\ell$. 
\end{lemma}

\begin{proof} We prove only 1). The computations needed for the proof of 2) are similar. Let $g_{1}, g_{2} \in G_{m}$. Suppose that $g_{1}=
\begin{bmatrix}
a_{1} & b_{1} \\
c_{1} & d_{1}
\end{bmatrix}$ and $g_{2}=
\begin{bmatrix}
a_{2} & b_{2} \\
c_{2} & d_{2}
\end{bmatrix}$. We consider the following cases:
\begin{enumerate}
\item[a)] $c_{1}=0, c_{2}=0$.
\item[b)] $c_{1}\neq 0, c_{2}=0$. 
\item[c)] $c_{1}=0, c_{2}\neq 0$. 
\item[d)] $c_{1}\neq 0, c_{2}\neq 0$.
\end{enumerate}
and in each case we show that $c(g_{1},g_{2})=1$. We have \[  g_{1}g_{2}=
\begin{bmatrix}
a_{1}a_{2}+b_{1}c_{2} & a_{1}b_{2}+b_{1}d_{2}\\
 a_{2}c_{1}+c_{2}d_{1} & c_{1}b_{2}+d_{1}d_{2}
\end{bmatrix}.
\]
For a) if $c_{1}=c_{2}=0$, we have
\[
 c(g_{1},g_{2}) =\left\langle\frac{d_{1}d_{2}}{d_1}, \frac{d_{1}d_{2}}{d_{2}}\right\rangle\ = \left\langle d_2, d_1 \right\rangle =1.
\]
For b) if $c_{1} \neq 0$, and  $c_{2}=0$, we have
\[
c(g_1,g_2)=\left\langle\frac{a_2c_1}{c_1}, \frac{a_2c_1}{d_2}\right\rangle\ = \left\langle a_2,\frac{a_2c_1}{d_2} \right\rangle =1. 
\]
For c) if $c_{1}=0$, and $c_{2}\neq 0$, we have
\[
c(g_{1},g_{2})=\left\langle\frac{c_{2}d_{1}}{d_{1}}, \frac{c_{2}d_{1}}{c_{2}}\right\rangle\ = \left\langle c_{2},d_{1}\right\rangle =1.
\]
For d) suppose that $c_{1} \neq 0$, and $c_{2}\neq 0$. Assume that $a_{2}c_{1}+c_{2}d_{1}\neq 0$. Let $\alpha = {a_{2}}^{-1}{c_{1}}^{-1}c_{2}d_{1}$. We have 
\begin{align*}
c(g_1,g_2)&= \left\langle \frac{a_2c_1+c_2d_1}{c_1}, \frac{a_2c_1+c_2d_1}{c_2}\right\rangle \\
&= \left\langle a_2(1+\alpha), d_1(1+\alpha^{-1}) \right\rangle \\
&=  \left\langle 1+\alpha , 1+\alpha^{-1}   \right\rangle \\
&=  \left\langle 1+\alpha, -(1+\alpha)(-\alpha^{-1})   \right\rangle \\
&=  \left\langle 1+\alpha, -(1 + \alpha)   \right\rangle   \left\langle 1+\alpha,   -\alpha^{-1}  \right\rangle    \\
&=  \left\langle \alpha, 1 \right\rangle ^{-1}\\
&= 1.
\end{align*}
On the other hand, if $a_{2}c_{1}+c_{2}d_{1}=0$, we have
\begin{align*}
c(g_{1},g_{2})&= \left\langle \frac{c_{1}b_{2}+d_{1}d_{2}}{c_{1}}, \frac{c_{1}b_{2}+d_{1}d_{2}}{c_{2}}\right\rangle \\
&= \left\langle b_{2}+{c_{1}}^{-1}d_{1}d_{2}, (b_{2}+{c_{1}}^{-1}d_{1}d_{2}){c_{2}}^{-1}c_{1}\right\rangle \\
&= \left\langle b_{2}+{c_{1}}^{-1}d_{1}d_{2}, -(b_{2}+{c_{1}}^{-1}d_{1}d_{2})\right\rangle \left\langle b_{2}+{c_{1}}^{-1}d_{1}d_{2}, -{c_{2}}^{-1}c_{1} \right\rangle \\
&= \left\langle b_{2}+{c_{1}}^{-1}d_{1}d_{2}, -{c_{2}}^{-1}c_{1} \right\rangle \\
&= \left\langle b_{2}+{c_{1}}^{-1}d_{1}d_{2}, \frac{d_{1}}{a_{2}}\right\rangle \\
&= 1. \qedhere
\end{align*} 
\end{proof}

\begin{remark} In the above cocycle computations, we have used $a_{2}, d_{1}, d_{2} \in 1+\mathfrak{p^{m}}\subset 1+\mathfrak{p}$ for $m\geq 1$ and Lemma~\ref{elemnts-of-1+p-square} to simplify the calculations. We have also used property 6) of Proposition~\ref{properties of the Hilbert symbol} in d) above. 
\end{remark}

\noindent For $m\geq 1$, let $\widetilde{G}_{m}, \widetilde{H}_{m}, \widetilde{U}^{-}_{m}, \widetilde{T}_{m}$ and $ \widetilde{U}_{m}$ denote the inverse image under the projection $p: \widetilde{G}\rightarrow G$ of $G_{m}, H_{m}, U^{-}_{m}, T_{m}$ and $U_{m}$ respectively. We have the following lemma which enables us to adapt the compact approximation construction of Rodier to $\widetilde{\SL}(2, F)$.

\begin{lemma}\label{basic lemma to get compact approx for SL(2)-tilde} Let $\psi_{0}$ be a non-trivial character of $F$ with $\Ker(\psi_{0})=\mathfrak{o}$. For $m \geq 1,$ we have\\

\begin{enumerate}
    \item[\emph{1)}] $\widetilde{G}_{m} = \widetilde{U}_{m}^{-} \widetilde{T}_{m} \widetilde{U}_{m}$.\\
    
    \item[\emph{2)}] For $(x,\epsilon)\in \widetilde{G}_{m},$ define $\tilde{\chi}_{m} : \widetilde{G}_{m} \to \mathbb{C}^{\times}$ as 
    \[\tilde{\chi}_{m}((x,\epsilon))= \epsilon \psi_{0}(\varpi^{-2m} p(u,1)), \]
    where $(x,\epsilon)= (u^{-}, 1)(t,\epsilon)(u,1)$.
    Then, $\tilde{\chi}_{m}$ is a character of $\widetilde{G}_{m}$.\\
    
    \item[\emph{3)}] $\widetilde{H}_{m} = (d^{m},1) \widetilde{G}_{m} (d^{m},1)^{-1}$. \\
    
    \item[\emph{4)}] Define $\tilde{\psi}_{m} : \widetilde{H}_{m} \to \mathbb{C}^{\times}$ as 
    \[\tilde{\psi}_{m}((x, \epsilon))= \tilde{\chi}_{m} ((d^m,1)^{-1} (x,\epsilon) (d^m,1)).\]
    Then, $\tilde{\psi}_{m}$ is a character of $\widetilde{H}_{m}$. 
   
\end{enumerate}
\end{lemma}

\begin{proof}  \hfill\\ 
\begin{enumerate}

 \item[1)] Since $ U^{-}_{m}, T_{m}$ and $U_{m}$ are subgroups of $G_{m}$ and  $p: \widetilde{G}\rightarrow G$ is a homomorphism, we have that  $ \widetilde{U}_{m}^{-} \widetilde{T}_{m} \widetilde{U}_{m} \subseteq \widetilde{G}_{m}$.
           For $(x, \epsilon) \in \widetilde{G}_{m},$ we have $p(x, \epsilon)=x \in G_m$. Using the Iwahori Factorization of $G_m,$ we have  $x=u^- tu$. 
           By part 1) of Lemma \ref{G-tilde-splits-over-G_m-and-H_m}, we get $c(u^-t, u) = 1 = c(u^-, t).$         
           Thus we have  $$(x, \epsilon) = (u^-, 1)(t,\epsilon)(u,1).$$

\item[2)] 
We clearly have $(x,\epsilon) = (u^-t u, \epsilon)$. Therefore,
\begin{align*}
\tilde{\chi}_{m}((x,\epsilon)) &= \epsilon \psi_0(\varpi^{-2m} p(u,1))\\
&= \epsilon \psi_0(\varpi^{-2m} u) \\
&= \epsilon \chi_{m}(x).
\end{align*}
Applying Lemma \ref{G-tilde-splits-over-G_m-and-H_m} we have $c(g,h)=1, \forall g,h \in G_{m}$. Thus, 
\begin{align*}
\tilde{\chi}_{m}((x, \epsilon)(y, \beta)) &= \tilde{\chi}_{m}((xy, c(x,y)\epsilon \beta))\\
&= \epsilon\beta\chi_{m}(xy)\\
&= \epsilon\chi_{m}(x)\beta\chi_{m}(y)\\
&= \tilde{\chi}_{m}((x, \epsilon))\tilde{\chi}_{m}((y, \beta)).
\end{align*}

\item[3)] Recall that $H_m = d^m G_m d^{-m}.$ Since $\widetilde{H}_m \cong H_m \times \mu_2,$ we have that $ (d^m,1) \widetilde{G}_{m} (d^m,1)^{-1} \subseteq \widetilde{H}_{m}.$ 
Conversely, let $(y, \beta) \in \widetilde{H}_{m}.$ Take $(z, \gamma) \in \widetilde{G}_m,$ where  $z = d^{-m} y d^m$ and $ \gamma = \beta \alpha^{-1}$ with $\alpha = c(d^m z,d^{-m}) c(d^m,z) c(d^m,d^{-m})^{-1}.$ It is direct to see that $(d^m,1) (z, \gamma)(d^m,1)^{-1} = (y, \beta).$ \\

\item[4)] We have 
\begin{align*}
\tilde{\psi}_{m}((h_{1},\epsilon_{1})(h_{2},\epsilon_{2})) &= \tilde{\chi}_{m}({(d^{m},1)}^{-1}(h_{1},\epsilon_{1})(h_{2},\epsilon_{2})(d^{m},1))\\
&=\tilde{\chi}_{m}({(d^{m},1)}^{-1}(h_{1},\epsilon_{1})(d^{m},1){(d^{m},1)}^{-1}(h_{2},\epsilon_{2})(d^{m},1))\\
&=\tilde{\chi}_{m}({(d^{m},1)}^{-1}(h_{1},\epsilon_{1})(d^{m},1))\tilde{\chi}_{m}({(d^{m},1)}^{-1}(h_{2},\epsilon_{2})(d^{m},1))\\
&=\tilde{\psi}_{m}((h_{1},\epsilon_{1}))\tilde{\psi}_{m}((h_{2},\epsilon_{2})). \qedhere
\end{align*}
\end{enumerate}    
\end{proof}

\begin{lemma}\label{lemma needed to show characters of H_m agree}
Let $\tilde{\psi}_{m}$ be the character of $ \widetilde{H}_{m}$ defined in Lemma \ref{basic lemma to get compact approx for SL(2)-tilde}. Then, we have 
$$\tilde{\psi}_{m} ((x,\epsilon) )=\epsilon \psi_{m}(x).$$
\end{lemma}

\begin{proof}
 Since $d^{-m}x d^{m} \in G_m,$ we can write $d^{-m}x d^{m}= u^{-}t u.$ Let $\eta =  c(d^{-m}x, d^m) c(d^{-m}, x) c(d^m, d^{-m})^{-1}$. Suppose that $x = \begin{bmatrix}
     \alpha & \beta \\
     \gamma & \delta
 \end{bmatrix}.$ Then, we have $c(d^m, d^{-m}) = \langle \varpi^{-m} \, , \varpi^m  \, \rangle,$ 
 \begin{equation*}
	c(d^{-m}x, d^m) = \begin{cases}
		\langle \varpi^{m} \, , \gamma \varpi^{-m}  \, \rangle, & \gamma \neq 0 \\
		\langle \varpi^{m} \, , \delta \varpi^{-m}  \, \rangle, & \gamma = 0
	\end{cases} \quad \text{and} \quad c(d^{-m}, x) = \begin{cases}
		\langle \gamma \, ,\varpi^{-m}  \, \rangle, & \gamma \neq 0 \\
		 \langle \delta \, ,\varpi^{-m}  \, \rangle, & \gamma = 0.
	\end{cases}
\end{equation*}
An easy computation gives $\eta =1$, and it follows that 
 $$(d^{m},1)^{-1}(x,\epsilon)(d^{m},1)  =  (u^{-},1)(t, \epsilon)(u,1).$$    
Thus we have, 
\begin{align*}
\tilde{\psi}_m((x,\epsilon))&=\tilde{\chi}_m({(d^{m},1)}^{-1}(x,\epsilon)(d^{m},1)) \\
&=\tilde{\chi}_m((u^{-},1)(t, \epsilon)(u,1))\\
&=\epsilon\psi_0({\varpi}^{-2m} p(u,1))\\
&=\epsilon\psi_0({\varpi}^{-2m} u)\\
&=\epsilon\chi_m(d^{-m}x d^{m}) \\
&=\epsilon\psi_m(x). \qedhere
\end{align*}
\end{proof}
\noindent From Lemma \ref{G-tilde-splits-over-G_m-and-H_m}, we have $\widetilde{H}_{m} \cong H_{m}\times \mu_{2}$. Let $\tilde{\psi}_{m}$ be the character of $\widetilde{H}_{m}$ defined by 
\begin{equation}\label{character of H_m tilde via lifting}
    \tilde{\psi}_{m}((x, \epsilon)) = \epsilon \psi_{m}(x).
\end{equation}
By Lemma \ref{lemma needed to show characters of H_m agree}, it is clear that the character 
$\tilde{\psi}_{m}$ of $\widetilde{H}_{m}$ defined in Lemma \ref{basic lemma to get compact approx for SL(2)-tilde} and \eqref{character of H_m tilde via lifting} agree. It is clear that $\widetilde{H}_{m}$ is open in $\widetilde{G}$.  Since $p: \widetilde{G} \rightarrow G$ is a proper map, it follows that $\widetilde{H}_{m}$ is compact in $\widetilde{G}$. Let $B^{-}$ be the subgroup of lower triangular matrices in $G$ and write $\widetilde{B}^- = p^{-1}(B^{-})$. It can be shown that the collection  $\{ (\widetilde{H}_{m}, \tilde{\psi}_{m}): m \geq 1 \}$ satisfies the conditions analogous to Lemma 2 in \cite{Rod}. We record it in the following Lemma.

\begin{lemma}\label{Rodier-Lemma-2-in-covering-setup} We have \\

\begin{enumerate}
\item[\emph{1)}] $\widetilde{H}_{m} \cap \widetilde{U}$ is increasing and $\widetilde{H}_{m} \cap \widetilde{B}^-$ is decreasing sequence of compact open subgroups of $\widetilde{U}$ and $ \widetilde{B}^-$ respectively. \\

\item[\emph{2)}] $\displaystyle \bigcup_{m \geq 1}(\widetilde{H}_{m} \cap \widetilde{U}) = \widetilde{U}$ and $\displaystyle \bigcap_{m \geq 1}(\widetilde{H}_{m} \cap \widetilde{B}^-) = \{(I_2, \pm 1)\}$.  \\
\vspace{0.3 cm}

\item[\emph{3)}] $\tilde{\psi}_{m} \big |_{\widetilde{H}_{m} \cap \widetilde{U}} = \tilde{\psi} \big |_{\widetilde{H}_{m} \cap \widetilde{U}}$. 
\end{enumerate}
\end{lemma}

\begin{proof} \hfill \\
\begin{enumerate}
\item[1)] Since $p:\widetilde{G}\rightarrow G$ is a continuous and surjective homomorphism 1) follows. \\
        
\item[2)] Clearly $\displaystyle \bigcup_{m \geq 1} (\widetilde{H}_m \cap \widetilde{U}) \subseteq \widetilde{U}$. For $(u, \epsilon) \in \widetilde{U}$, using $\{(H_m, \psi_m): m \geq 1\}$ is a compact approximation for the pair $(U, \psi)$, we have $u\in (H_{m} \cap U)$ for some $m$. Thus, 
\[(u, \epsilon)\in p^{-1}(u) \subseteq p^{-1}(H_m \cap U) \subseteq p^{-1}(H_m)\cap p^{-1}(U)= \widetilde{H}_m \cap \widetilde{U}.\]

To prove the second part,  we note that ${H}_{m} \cap B^-$ splits in $\widetilde{G}$  for $m \geq 1$ (see Lemma~\ref{G-tilde-splits-over-G_m-and-H_m}). Since $\widetilde{H}_{m} \cap \widetilde{B}^- = \widetilde{ {H}_{m} \cap B^-},$ result follows.  \\

\item[3)] Let $(x,\epsilon) \in \widetilde{H}_m \cap \widetilde{U}$. Then  $p(x, \epsilon)=x \in H_m \cap U$ and we have 
\[
\tilde{\psi}_{m}(x, \epsilon) = \epsilon \psi_{m}(x)= \epsilon \psi(x) = \tilde{\psi} (x, \epsilon).  \qedhere
\]

\end{enumerate}
\end{proof}

\noindent Using Lemma \ref{Rodier-Lemma-2-in-covering-setup}, we can adapt Rodier's method to the case of $\widetilde{G}$. Thus for any irreducible smooth genuine representation $\pi$ of $\widetilde{G},$ we have
\begin{equation}\label{Roder theorem for double cover of SL(2)}
    \dim_{\mathbb{C}} \Hom_{\widetilde{H}_{m}}(\pi, \tilde{\psi}_{m}) = \dim_{\mathbb{C}} \Hom_{\widetilde{U}}(\pi, \tilde{\psi})
\end{equation}
for all large enough $m$.

\section{Proof of the main theorem}\label{main-theorem} In this section, we prove the main result of this paper. For the sake of clarity, we recall the statement below. 

\begin{theorem}\label{main theorem} Let $(\pi, V)$ be an irreducible smooth genuine $\tilde{\psi}$-generic representation of $\widetilde{G}$. Suppose that $\pi$ is self-dual. There exists $\tilde{s}\in \widetilde{G}$ with $\tilde{s}^{2}= (-I_2, 1)$ such that 
\[\varepsilon(\pi)=\omega_{\pi}(\tilde{s}^{2}). \]
\end{theorem}
Before we proceed further, we prove some preliminary results that we need for proving Theorem \ref{main theorem}. 

\begin{lemma}\label{cocycle lambda} Let $a\in F^{\times}$ such that $a^{2}=-1$ and let $s=\begin{bmatrix} a & 0 \\ 0 & a^{-1}\end{bmatrix}\in T$. For $h \in H_{m}$, we have 
\[c(sh,{s}^{-1})c(s,h){c(s,{s}^{-1})}^{-1}=1.\]
\end{lemma}

\begin{proof} We have $c(s, s^{-1})=\langle a, a \rangle$. Let   
$h = \begin{bmatrix}
p & q \\
r & y
\end{bmatrix} \in H_{m}$ and $\lambda = c(sh,{s}^{-1})c(s,h){c(s,{s}^{-1})}^{-1}$. We have
$$ sh =  \begin{bmatrix}
ap & aq \\
a^{-1} r& a^{-1}y
\end{bmatrix} \text{ and }
 sh{s}^{-1}=
\begin{bmatrix}
p & -q \\
- r & y
\end{bmatrix}.$$  
We consider the case when $r$ is either zero or non-zero and in each case we show that $\lambda =1$. \\

\begin{enumerate}

\item[a)] If $r=0,$ then  $c(s,h) =\left\langle y, {a}^{-1}\right\rangle$ and $c(sh,{s}^{-1}) =\left\langle\ a, {a}^{-1}\right\rangle \left\langle\ a, y\right\rangle.$ Using Lemma \ref{elemnts-of-1+p-square}, we get $c(s,h) = 1$ and $c(sh,{s}^{-1}) =\left\langle\ a, {a}^{-1}\right\rangle.$ Thus we have 
\[
\lambda = \langle a, a^{-1} \rangle \langle a, a\rangle ^{-1} =1.
\]

\item[b)] Suppose that $r \neq 0$. We have $c(s,h)=\langle r, a\rangle$ and $c(sh,s^{-1})= \langle -a
, - r\rangle$. Thus, 
\begin{align*}
c(sh,{s}^{-1})c(s,h){c(s,{s}^{-1})}^{-1}&= \langle -a
, -r \rangle \langle a, ra \rangle \\
&=\langle -a
, -r\rangle \langle a, -a \rangle \langle a, -r \rangle \\
&= \langle -a
, -r \rangle \langle a, -r \rangle \\
&=\langle {-a}^{2}
, -r \rangle \\
&=1.   \qedhere
\end{align*}

\end{enumerate}
\end{proof}

\begin{lemma} Let $a\in F^{\times}$ such that $a^{2}=-1$ and let $s=\begin{bmatrix} a & 0 \\ 0 & a^{-1}\end{bmatrix}\in T$. Let 
$\tilde{s}=(s,\varepsilon)\in \widetilde{G}$ and $\tilde{h}=(h,\eta)\in \widetilde{H}_{m}$. Then \\

\begin{enumerate}
\item[\emph{1)}] $\tilde{s}^{2}\in Z(\widetilde{G})$. \\

\item[\emph{2)}] $\tilde{\psi}(\tilde{s}\tilde{u}\tilde{s}^{-1})=\tilde{\psi}^{-1}(\tilde{u}), \forall \tilde{u} \in \widetilde{U}$.\\

\item[\emph{3)}] $\tilde{s}\widetilde{H}_{m}\tilde{s}^{-1}=\widetilde{H}_{m}$. \\

\item[\emph{4)}] $\tilde{\psi}_{m}(\tilde{s}\tilde{h}\tilde{s}^{-1})=\tilde{\psi}_{m}^{-1}(\tilde{h}), \forall \tilde{h} \in \widetilde{H}_{m}$.
\end{enumerate}
\end{lemma}

\begin{proof}  \hfill \\

\begin{enumerate}

\item[1)] Since $-1$ is a square in $F^{\times}$, we get $c(s, s) =1$ and it follows that $\tilde{s}^{2}= (-I_2, 1)$. Note that $c(-I_2, x) = c(x, -I_2)$ for any $x \in G.$ Thus $\tilde{s}^{2}\in Z(\widetilde{G})$. \\

\item[2)] Let $\tilde{u}=(u, \eta) \in \widetilde{U}$.  It is easy to see that $c(u,{u}^{-1})=c(s,u)=1$ and $c(su,{s}^{-1})= c(s,{s}^{-1})=  \langle a,a \rangle$. Thus we have 
\[
\tilde{s}\tilde{u}\tilde{s}^{-1} = (sus^{-1}, c(su, s^{-1})c(s,u)c(s, s^{-1})^{-1}\eta)= (su{s}^{-1},\eta).
\]
Since $sus^{-1} \in U,$ we get $\tilde{s}\tilde{u}\tilde{s}^{-1} \in \widetilde{U}.$
By Lemma \ref{Prasad's-lemma-SL(2)}, we have
\[ \tilde{\psi}(\tilde{s}\tilde{u}\tilde{s}^{-1})=\eta\psi(su{s}^{-1})=\eta{\psi}^{-1}(u)
={\tilde{\psi}}^{-1}(\tilde{u}).\]

\item[3)] We have, 
$\tilde{s}\tilde{h}\tilde{s}^{-1} = (sh{s}^{-1}, \lambda \eta ),$ where $\lambda = c(sh,{s}^{-1})c(s,h){c(s,{s}^{-1})}^{-1}$. Using Lemma~\ref{cocycle lambda}, we have $\lambda=1$. 
By Lemma~\ref{Prasad's-lemma-SL(2)}, $s{H}_{m}{s}^{-1}=H_{m}.$ It follows that $\tilde{s}\widetilde{H}_{m}\tilde{s}^{-1} \subseteq \widetilde{H}_{m}$. Suppose that  
$h = \begin{bmatrix}
p & q \\
r & y
\end{bmatrix}.$ Take $h_1 = \begin{bmatrix}
p & -q \\
-r & y
\end{bmatrix} \in H_m.$ Then, we have $ s h_1 s^{-1} = h$ as $a^2 = -1.$ By Lemma~\ref{cocycle lambda}, we have $c(sh_1,{s}^{-1})c(s,h_1){c(s,{s}^{-1})}^{-1} =1$ and it follows that $\tilde{s}(h_1, \eta) \tilde{s}^{-1} = \tilde{h}.$
The result follows. \\

\item[4)] We clearly have, $\tilde{s}\tilde{h}\tilde{s}^{-1} = (sh{s}^{-1}, \eta).$ By Lemma \ref{Prasad's-lemma-SL(2)},  $$\tilde{\psi}_{m}(\tilde{s}\tilde{h}\tilde{s}^{-1}) = \eta\psi_{m}(sh{s}^{-1})
= \eta\psi_{m}^{-1}(h).$$ On the other hand, using Lemma \ref{G-tilde-splits-over-G_m-and-H_m}, we have $$\tilde{\psi}_{m}(\tilde{h}^{-1}) = \eta \psi_{m}(h^{-1}).$$ 
\end{enumerate} 
\end{proof}

\noindent Choose $m$ large enough and denote the pair $(\widetilde{H}_{m}, \tilde{\psi}_{m})=(\widetilde{K}, \tilde{\psi}_{\widetilde{K}}).$ Since the representation $\pi$ of $\widetilde{G}$ is $\tilde{\psi}$-generic, by \eqref{Roder theorem for double cover of SL(2)} and Theorem \ref{Szpruch}, we have
\begin{equation}\label{dimension-equal-0ne-statement-tocarryout-computation}
    \dim_{\mathbb{C}} \Hom_{\widetilde{K}}(\pi, \tilde{\psi}_{\widetilde{K}}) = \dim_{\mathbb{C}} \Hom_{\widetilde{U}}(\pi, \tilde{\psi})=1.
\end{equation}
Thus we see that the character $\tilde{\psi}_{\widetilde{K}}$ occurs with multiplicity one in the restriction of $\pi$ to $\widetilde{K}$.

\subsection{Proof of main theorem}\label{Proof-main-theorem} 

Let  $(\widetilde{K}, \tilde{\psi}_{\widetilde{K}})$ be as in \eqref{dimension-equal-0ne-statement-tocarryout-computation}. Let  $(~, ~ )$ be the non-degenerate $\widetilde{G}$-invariant bilinear form on $V$. Since $\tilde{\psi}_{\widetilde{K}}$ occurs with multiplicity one in $\pi|_{\widetilde{K}}$ and $\pi$ is ${\widetilde{K}}$-semi-simple, there exists $0 \neq v_{0}\in V$ such that $\pi(h)v_{0}=\tilde{\psi}_{\widetilde{K}}(h)v_{0},$ for all $h\in \widetilde{K}$. Using the fact that $\tilde{s}$ normalizes $\widetilde{K}$ and $\tilde{\psi}_{\widetilde{K}}(\tilde{s}^{-1}h\tilde{s})=\tilde{\psi}_{\widetilde{K}}^{-1}(h)$, we have $$\pi(h\tilde{s})v_{0}=\tilde{\psi}_{\widetilde{K}}^{-1}(h)\pi(\tilde{s})v_{0}, \forall h\in \widetilde{K}.$$ 
Since $(~, ~)$ is $\widetilde{G}$-invariant, we have 
\begin{equation}\label{for isotropic vectors}
      (v_0, v_0) = \tilde{\psi}_{\widetilde{K}}^2(h) (v_0, v_0), \text{ for all } h\in \widetilde{K}.
\end{equation}
We consider the cases where $\tilde{\psi}_{\widetilde{K}}\neq \tilde{\psi}_{\widetilde{K}}^{-1}$ and $\tilde{\psi}_{\widetilde{K}}=\tilde{\psi}_{\widetilde{K}}^{-1}$. We will show that in both cases
\[(\pi(\tilde{s})v_{0}, v_{0})\neq 0.\]
\begin{enumerate} 
\item[a)] Suppose that $\tilde{\psi}_{\widetilde{K}}\neq \tilde{\psi}_{\widetilde{K}}^{-1}$. Taking $h_0 \in \widetilde{K}$ such that $\tilde{\psi}_{\widetilde{K}}^2(h_0) \neq 1$ and using \eqref{for isotropic vectors}, we get that $v_0$ is an isotropic vector. Similarly, $\pi(\tilde{s})v_0$ is also an isotropic vector. Also, it is clear that  $\{v_{0}, \pi(\tilde{s})v_{0}\}$ is linearly independent. Consider the subspace $W$ of $V$ spanned by the vectors $v_{0}$ and $ \pi(\tilde{s})v_{0}$. It is easy to see that $W$ is $\widetilde{K}$-invariant. We shall show that the restriction of $(\, , \,)$ to $W \times W$ is  non-degenerate. Suppose that $(\pi(\tilde{s})v_0, w) = 0$ for all $w \in W$. 
Since $(\,, \,): V \times V \to \C$ is non-degenerate and $\pi$ is ${\widetilde{K}}$-semi-simple, there exists an irreducible $\widetilde{K}$-invariant subspace $W'$ of $V$ such that $W' \cap W = \{0\}$ and $( \pi(\tilde{s})v_0 \,,  \, v) \neq 0$ for some $0 \neq v \in W'.$   For $x \in W',$ define $b_x: \langle \pi(\tilde{s}) v_0 \rangle \to \C$ as $$b_x(y) = (y, x).$$  The map $b: W' \to \langle \pi(\tilde{s}) v_0 \rangle^{\vee}$ defined by $x \mapsto b_x$ is non-zero and  $b \in \Hom_{\widetilde{K}}(\pi|_{W'}, \tilde{\psi}_{\widetilde{K}}).$ By Schur's lemma, $\pi|_{W'} \cong \tilde{\psi}_{\widetilde{K}}$ as $\widetilde{K}$-representations. This implies that the character $\tilde{\psi}_{\widetilde{K}}$ occurs in $\pi|_{\widetilde{K}}$ with multiplicity strictly greater than one. This is a contradiction. Thus $W$ is a non-degenerate subspace of $V,$ and we have $(\pi(\tilde{s})v_{0}, v_{0})\neq 0.$ \\

\item[b)] Suppose that $\tilde{\psi}_{\widetilde{K}} = \tilde{\psi}_{\widetilde{K}}^{-1}$. Then, there exists $ \alpha \in \C^{\times}$ such that $\pi(\tilde{s}) v_0 = \alpha v_0.$ Hence, $W$ is a one dimensional subspace of $V$ spanned by $v_0.$  In this case, one can show that $W$ is a non-degenerate subspace of $V$. Indeed, if $(v_0, v_0) =0,$ then as in a) we can show that $\tilde{\psi}_{\widetilde{K}}$ occurs in $\pi|_{\widetilde{K}}$ with multiplicity strictly greater than one, which is not possible. Hence, we get $$(\pi(\tilde{s})v_0, v_0) \neq 0.$$  
\end{enumerate}
The result follows by using $(\, , \, )$ is $\widetilde{G}$-invariant. Indeed, 
\[(v_{0}, \pi(\tilde{s})v_{0})= (\pi(\tilde{s})v_{0}, \pi(\tilde{s}^{2})v_{0})= \omega_{\pi}(\tilde{s}^{2})(\pi(\tilde{s})v_{0}, v_{0}). \]

\providecommand{\bysame}{\leavevmode\hbox to3em{\hrulefill}\thinspace}
\providecommand{\MR}{\relax\ifhmode\unskip\space\fi MR }
\providecommand{\MRhref}[2]{%
  \href{http://www.ams.org/mathscinet-getitem?mr=#1}{#2}
}
\providecommand{\href}[2]{#2}

\end{document}